\documentclass[12pt]{amsart}

\usepackage[dvipsnames]{xcolor}
\usepackage[utf8]{inputenc}
\usepackage{amsmath,amsthm,amssymb}
\usepackage{indentfirst}
\usepackage{url}
\usepackage{tikz-cd}
\usepackage[colorlinks, citecolor=ForestGreen]{hyperref}
\usepackage{colonequals}
\usepackage{graphicx}
\usepackage{enumerate}
\usepackage{palatino}
\usepackage{mathrsfs,mathtools}
\usepackage[alphabetic]{amsrefs}

\usepackage[margin=0.8in]{geometry}

\newtheorem{thm}[subsection]{Theorem}
\newtheorem{lem}[subsection]{Lemma}

{
\theoremstyle{definition}
\newtheorem{remx}[subsection]{Remark}
\newtheorem{defnx}[subsection]{Definition}
\newtheorem{examplex}[subsection]{Example}
}
\newenvironment{rem}
{\pushQED{\qed}\remx}
{\popQED\endremx}
\newenvironment{defn}
{\pushQED{\qed}\defnx}
{\popQED\enddefnx}
\newenvironment{example}
{\pushQED{\qed}\examplex}
{\popQED\endexamplex}

\newcommand{\ZZ}{\mathbb Z}
\newcommand{\RR}{\mathbb R}
\newcommand{\red}{\mathrm{red}}
\newcommand{\NW}{\mathrm{NW}}
\newcommand{\NE}{\mathrm{NE}}
\newcommand{\SW}{\mathrm{SW}}
\newcommand{\SE}{\mathrm{SE}}
\DeclareMathOperator{\inv}{inv}
\DeclareMathOperator{\area}{area}

\definecolor{darkred}{rgb}{0.7,0,0}
\definecolor{pipeone}{rgb}{0.7,0,0}
\definecolor{pipetwo}{rgb}{0,0.7,0}
\definecolor{pipethree}{rgb}{0,0,0.7}

\newcommand{\demph}[1]{{\color{darkred}\emph{#1}}}

\begin{document}
\title[Growth rate of Schubert specialization]{Existence of asymptotic growth rate of principal specializations of Schubert polynomials}
\author{Linus Setiabrata}
\address{Linus Setiabrata, Department of Mathematics, Massachusetts Institute of Technology, Cambridge, MA 02139.}
\email{setia@mit.edu}
\date{\today}
\maketitle

\begin{abstract}
Let $u(n)$ denote the maximum of the principal specializations $\mathfrak S_w(1,\dots,1)$ of Schubert polynomials over all $w\in S_n$. We show that $\frac1{n^2}\log_2 u(n)$ converges as $n\to\infty$, answering a question of Stanley. Our argument is to show that the total number $a(n)$ of reduced pipe dreams of size $n$ satisfies $a(kn)\geq 2^{-\varepsilon k^2n^2}a(n)^{k^2}$ for all $k$ once $n$ is large. The proof assembles pieces of $k^2$ reduced pipe dreams of size $n$ into a pipe dream of size $kn$ in which few pairs of pipes cross more than once.
\end{abstract}

\section{Introduction}

The number of reduced pipe dreams for a permutation $w \in S_n$ is equal to the \emph{principal specialization} $\mathfrak S_w(1,\dots,1)$ of the Schubert polynomial of $w$, and it has a geometric interpretation as the degree of the matrix Schubert variety of $w$ \cite{km05} as well as a representation theoretic interpretation as the dimension of the Schubert module $\mathcal M_{D(w)}$ \cite{kp87}. Set
\[
u(n)\colonequals \max_{w\in S_n}\mathfrak S_w(1,\dots,1)\qquad\textup{ and }\qquad a(n)\colonequals\sum_{w\in S_n}\mathfrak S_w(1,\dots,1).
\]
Stanley \cite{stanley17} observed that
\[
\frac14\leq \liminf_{n\to\infty}\frac{\log_2 u(n)}{n^2}\leq \limsup_{n\to\infty}\frac{\log_2 u(n)}{n^2}\leq \frac12
\]
and asked whether the limit exists. This limit surely \emph{ought} to exist, but the problem has proved surprisingly resistant to standard ideas in Schubert calculus, e.g., because of a dearth of explicit formulas for $\mathfrak S_w(1,\dots,1)$ and asymptotic techniques in this traditionally algebraic area. Furthermore, behavior at small $n$ generally does not predict behavior for larger $n$: for example Merzon--Smirnov \cite{ms16} conjectured that $u(n)$ is achieved by a \emph{layered} permutation, but Anderson--Panova--Petrov \cite{app26} 12 years later showed that this fails for $n = 17$(!). The main result of this paper answers Stanley's question in the affirmative.
\begin{thm}
\label{thm:main}
The limits
\[
\lim_{n\to\infty}\frac{\log_2 u(n)}{n^2}\qquad\textup{ and }\qquad \lim_{n\to\infty}\frac{\log_2 a(n)}{n^2}
\]
exist, and they are equal.
\end{thm}

Morales--Pak--Panova \cite[Section 4.1]{mpp19} observed that it is enough to treat $a(n)$, since $u(n)\leq a(n)\leq n!\cdot u(n)$ and $\log_2(n!) = O(n\log n)$. Our approach is inspired by \cite[Conjecture 4.1]{mpp19}, which had been aiming at proving monotonicity of the bounded sequence $\frac{\log_2 u(n)}{n^2}$. More precisely, we show the following $a(n)$-analogue of \cite[Conjecture 4.1]{mpp19}:

\begin{thm}
\label{thm:scaling}
For every $\varepsilon > 0$ there is an integer $n_0$ so that
\[
a(kn)\geq 2^{-\varepsilon k^2n^2}\cdot a(n)^{k^2}\qquad\textup{ for all } n\geq n_0 \textup{ and all } k \geq 1.
\]
\end{thm}

Theorem~\ref{thm:scaling} says that $\frac{\log_2 a(n)}{n^2}$ is increasing along multiples, up to an epsilon of room; by standard arguments this is enough to establish Theorem~\ref{thm:main}.

We learnt in conversations with David Anderson, Reuven Hodges, Mitchell Lee, Alejandro Morales, and Greta Panova the ideas that (1) the limits for $u(n)$ and $a(n)$ are the same, and (2) $a(n)$ could be better behaved from various analytic and probabilistic points of view. 

\subsection*{Strategy}
\begin{figure}[ht]
\includegraphics{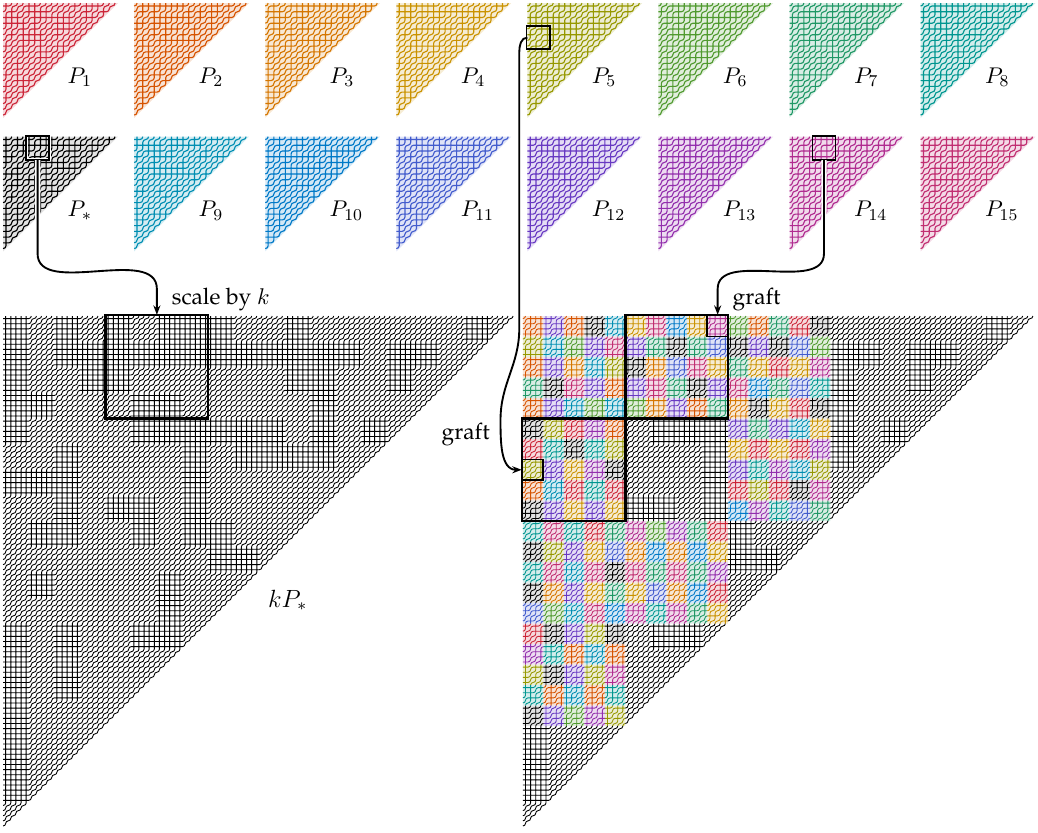}
\caption{Our strategy, for $n = 20$ and $k = 5$. Top: reduced pipe dreams in $\mathcal P$, of size $n = 20$, cut into blocks. Bottom left: the scaled pipe dream $kP_*$, of size $kn = 100$, with one scaled block outlined.\\ Bottom right: in most scaled blocks, we graft $k^2$ many blocks of pipe dreams in $\mathcal P$ in place of the corresponding block of $kP_*$. We draw each grafted square with the color of the pipe dream it comes from. Some blocks are unchanged from $kP_*$.}
\label{fig:strategy}
\end{figure}

To prove Theorem~\ref{thm:scaling}, we need to exhibit roughly $a(n)^{k^2}$ many reduced pipe dreams of size $kn$. We would like to do so by assembling $k^2$ reduced pipe dreams of size $n$ into one reduced pipe dream of size $kn$, in as many ways as possible. The difficulty is that being reduced is a global condition: two pipes that cross in one part of a pipe dream are not allowed to cross again in a faraway part. We tackle this difficulty essentially by assembling pipe dreams with care. See Figure~\ref{fig:strategy} for a cartoon.

We handle a large pipe dream using its \emph{height functions}, which record how many pipes with small labels pass to the northwest of a given point. These functions make it easier to work with pipe dreams as if they were ``at $n = \infty$'', and to cut, scale, and paste little pipe dreams into bigger pipe dreams. This notion comes from integrable probability and has precedent in \cite{mppy25,app26}.

Our argument uses three ingredients about height functions.
\begin{itemize}
\item Height functions satisfy a local rule~\eqref{eqn:local-rule} at each tile, whether or not the pipe dream is reduced. Any pair of functions satisfying~\eqref{eqn:local-rule} has the property that the difference between them is controlled by the difference on the top and right boundary (Lemma~\ref{lem:comparison}).
\item Height functions are Lipschitz. It will follow (Lemma~\ref{lem:affine} -- essentially by Rademacher's theorem) that, after cutting a large pipe dream into blocks of a suitable size, the height functions are nearly affine on most blocks.
\item Height functions determine the number of real crossings of a pipe dream up to a small error.
\end{itemize}
Then, we take a large collection $\mathcal P$ of reduced pipe dreams of size $n$ whose height functions are close to each other, and use it to construct many pipe dreams of size $kn$ in the following way. We cut the staircase $T_n$ into square blocks $B$; scaling up by $k$ cuts $T_{kn}$ into square blocks $kB$. Then, take a pipe dream $P_* \in \mathcal P$ and scale it by a factor of $k$ to get a pipe dream $kP_*$ of size $kn$. By the second ingredient, the height functions on $P_*$ are nearly affine on most blocks $B$. In these blocks, we replace $(kP_*)|_{kB}$ with $k^2$ many blocks $P|_B$ of independently chosen pipe dreams $P \in \mathcal P$. The resulting pipe dreams are distinct but may not be reduced. However, by the first ingredient, the height functions of the resulting pipe dreams are all close to those of the scaled pipe dream $kP_*$; then by the third ingredient these pipe dreams are reduced up to a small number of redundant crossings which we remove at a cost which vanishes in the limit. This process is summarized in Figure~\ref{fig:strategy}.

\subsection*{The value of the limit}

The asymptotic growth rate of $u(n)$ has attracted significant attention. Morales--Pak--Panova \cite{mpp19} studied the asymptotic growth rate of $\max \mathfrak S_w(1,\dots,1)$ as $w$ ranges over layered permutations. Variants of this problem have also been fruitful to study. For Grothendieck polynomials, the asymptotic growth rate of $\max_{w\in S_n}\mathfrak G_w^{(\beta)}(1,\dots,1)$ has been studied in \cite{mppy25,pp26}; these works brought tools from integrable probability and provide insight on, e.g., what the average pipe dream's permutation looks like. The asymptotic growth rate for Schubitopes is now also understood \cite{cs26} and work of Guo--Lin on the subject \cite{gl26} has led to best-in-class partial results towards Gao's conjecture \cite{gao21} on pattern positivity of Schubert principal specializations. One can also study variants of this problem for involution Schubert polynomials \cite{mmy26} or other specializations \cite{zhang25}.

Our argument does not compute the limit $L$ in Theorem~\ref{thm:main}. The best bounds in the literature are
\[
0.2932\ldots \leq L \leq 0.3774\ldots.
\]
The lower bound \cite{mpp19} comes from the asymptotic growth rate of $\max_w \mathfrak S_w(1,\dots,1)$ as $w$ ranges over layered permutations. The upper bound \cite{mppy25} comes from the enumeration of alternating sign matrices \cite{zeilberger96,kuperberg96}.

We suspect that the value of $L$ will prove to be profoundly wacky, and we find this problem interesting partly for this reason.

\subsection*{Roadmap of the paper}
In Section~\ref{sec:pipe-dreams} we recall background on pipe dreams and introduce height functions. In Section~\ref{sec:affine} we show that Lipschitz functions are nearly affine on most squares of a suitable size. We prove Theorem~\ref{thm:scaling} in Section~\ref{sec:scaling} and deduce Theorem~\ref{thm:main} in Section~\ref{sec:main}.

\subsection*{Use of AI}
Most results, and in particular all of Theorem~\ref{thm:scaling}, were proved by Claude, who also had the idea to study height functions of pipe dreams. I had the idea to compute the growth rate for $a(n)$ by copying the approach of \cite[Conjecture 4.1]{mpp19}. I also suggested it was not so unreasonable to try to assemble little pipe dreams into bigger pipe dreams, based on representation-theoretic considerations related to \cite[Conjecture 4.1]{mpp19}, but I was completely shocked when Claude actually made this work.

\subsection*{Acknowledgements}
I thank David Anderson, Ian Cavey, Jack Chen-An Chou, Reuven Hodges, Mitchell Lee, Alejandro Morales, Greta Panova, Leonid Petrov, and Avery St.\ Dizier for countless fascinating discussions about asymptotic Schubert calculus. I thank Igor Pak and Greta Panova for helpful comments on a previous version of this paper.

I thank especially Greta Panova for introducing me to the problem and Ian Cavey for thinking about maximizers with me. Early in 2025, Ian had the idea to think about maximizers ``in the tensor product'', which led to a lot of answers to questions that were maybe not as interesting as the ones already in the literature. These discussions ended up being the basis for my intuition and exploration about the existence and value of $\lim_{n\to\infty}\frac{\log_2 u(n)}{n^2}$.

\section{Pipe dreams and height functions}
\label{sec:pipe-dreams}

\subsection*{Pipe dreams and Schubert polynomials}
Consider a staircase grid $T_n\colonequals \{t_{ij}\colon i,j\geq 1,\ i + j \leq n\}$, where $t_{ij}$ denotes the tile in row $i$ from the top and column $j$ from the left. A \demph{pipe dream} of size $n$ is a tiling of $T_n$ using \demph{cross tiles} and \demph{bump tiles}. By placing \demph{half-bump tiles} on the antidiagonal $\{i + j = n+1\}$, a pipe dream can be viewed as a network of $n$ pipes running from the top edge of the grid to the left edge. We identify a pipe dream with the set $P\subseteq T_n$ of positions of the cross tiles.

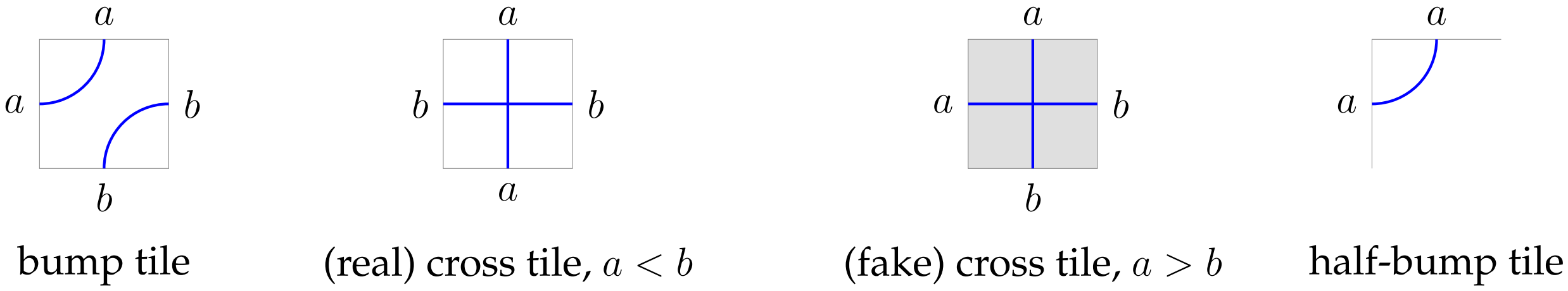
\begin{figure}[ht]
\centering
\begin{tikzpicture}[x=3.2em,y=3.2em,thick]
\begin{scope}
\draw[gray,ultra thin] (0,0) rectangle (1,1);
\draw[blue] (0.5,1) to[out=-90,in=0] (0,0.5);
\draw[blue] (1,0.5) to[out=180,in=90] (0.5,0);
\node[above] at (0.5,1) {$a$}; \node[right] at (1,0.5) {$b$};
\node[left] at (0,0.5) {$a$}; \node[below] at (0.5,0) {$b$};
\node at (0.5,-0.75) {bump tile};
\end{scope}
\begin{scope}[xshift=10em]
\draw[gray,ultra thin] (0,0) rectangle (1,1);
\draw[blue] (0.5,1) -- (0.5,0);
\draw[blue] (1,0.5) -- (0,0.5);
\node[above] at (0.5,1) {$a$}; \node[right] at (1,0.5) {$b$};
\node[left] at (0,0.5) {$b$}; \node[below] at (0.5,0) {$a$};
\node at (0.5,-0.75) {(real) cross tile, $a < b$};
\end{scope}
\begin{scope}[xshift=23em]
\fill[gray!25] (0,0) rectangle (1,1);
\draw[gray,ultra thin] (0,0) rectangle (1,1);
\draw[blue] (0.5,1) -- (0.5,0);
\draw[blue] (1,0.5) -- (0,0.5);
\node[above] at (0.5,1) {$a$}; \node[right] at (1,0.5) {$b$};
\node[left] at (0,0.5) {$a$}; \node[below] at (0.5,0) {$b$};
\node at (0.5,-0.75) {(fake) cross tile, $a > b$};
\end{scope}
\begin{scope}[xshift=33em]
\draw[gray,ultra thin] (0,0) -- (0,1) -- (1,1);
\draw[blue] (0.5,1) to[out=-90,in=0] (0,0.5);
\node[above] at (0.5,1) {$a$};
\node[left] at (0,0.5) {$a$};
\node at (0.5,-0.75) {half-bump tile};
\end{scope}
\end{tikzpicture}
\caption{Labels on the edges of a tile. A cross tile with $a > b$ is a fake crossing.}
\label{fig:tiles}
\end{figure}

We label the pipes with $1,\dots,n$ along the top edge, from left to right. We then trace the pipes through the rows of the grid from top to bottom, and through each row from right to left. When we arrive at a tile, the label $a$ on the top edge and the label $b$ on the right edge are known, and we label the left and bottom edges as in Figure~\ref{fig:tiles}.

\begin{defn}
A cross tile of $P$ is a \demph{real crossing} if $a < b$, and a \demph{fake crossing} if $a > b$. We write $P^\red\subseteq P$ for the set of real crossings of $P$, and we say that $P$ is \demph{reduced} if $P = P^\red$. We write $\partial(P)\in S_n$ for the permutation in which $\partial(P)(i)$ is the label on the left edge of row $i$.
\end{defn}

Tracing the pipes of $P$ amounts to computing the Demazure product of the simple transpositions corresponding to the cross tiles of $P$. The fake crossings are the letters which do not increase the length. Omitting these letters leaves a reduced word for the Demazure product; see \cite[Definition 3.1 and the proof of Lemma 3.4]{km04}. We record for later use:

\begin{lem}
\label{lem:real-crossings}
Let $P\subseteq T_n$ be any pipe dream.
\begin{enumerate}
\item The number $|P^\red|$ of real crossings of $P$ is equal to $\inv(\partial(P))$.
\item The pipe dream $P^\red$ is reduced, and $\partial(P^\red) = \partial(P)$.
\item A cross tile of $P$ is a fake crossing if and only if the two pipes at this tile have crossed before.
\end{enumerate}
\end{lem}

The \emph{Schubert polynomial} $\mathfrak S_w(\mathbf x)$ of a permutation $w \in S_n$ is a multivariate polynomial which represents the class of the Schubert variety $X_w$ in the flag variety $\mathcal F\ell(n)$ \cite{ls82}. For our purposes, this polynomial can be defined purely combinatorially using pipe dreams:

\begin{thm}[{\cite{bjs93,fk96}}]
\label{thm:pd}
For $w\in S_n$, we have
\[
\mathfrak S_w(\mathbf x) = \sum_{\substack{P\subseteq T_n\textup{ reduced}\\\partial(P) = w}}\ \prod_{t_{ij}\in P} x_i.
\]
In particular, $a(n)$ is the number of reduced pipe dreams of size $n$.
\end{thm}

\begin{rem}
\label{rem:monotone}
Because each reduced pipe dream in $T_n$ can also be viewed as living in $T_{n+1}$, the inequality $a(n) \leq a(n+1)$ holds. Because a reduced pipe dream can be viewed as a subset of $T_n$, we also have the bound $a(n) \leq 2^{n^2/2}$.
\end{rem}

\begin{figure}[ht]
\centering
\begin{tikzpicture}[x=3.6em,y=3.6em,thick]
\fill[gray!25] (0,1) rectangle (1,2);
\draw[gray,ultra thin] (0,0) -- (0,3) -- (3,3);
\draw[gray,ultra thin] (0,1) -- (1,1) -- (1,3);
\draw[gray,ultra thin] (0,2) -- (2,2) -- (2,3);
\begin{scope}[line width=1.4pt,line join=round]
\draw[pipeone] (0.5,3) to[out=-90,in=0] (0,2.5);
\draw[pipethree] (2.5,3) to[out=-90,in=0] (2,2.5) -- (1,2.5) to[out=180,in=90] (0.5,2) {[rounded corners=2.5pt] -- (0.5,1.5) -- (0,1.5)};
\draw[pipetwo] (1.5,3) -- (1.5,2) to[out=-90,in=0] (1,1.5) {[rounded corners=2.5pt] -- (0.5,1.5) -- (0.5,1)} to[out=-90,in=0] (0,0.5);
\end{scope}
\begin{scope}[every node/.style={font=\footnotesize}]
\node[above,pipeone] at (0.5,3) {$1$}; \node[above,pipetwo] at (1.5,3) {$2$}; \node[above,pipethree] at (2.5,3) {$3$};
\node[left,pipeone] at (0,2.5) {$1$}; \node[left,pipethree] at (0,1.5) {$3$}; \node[left,pipetwo] at (0,0.5) {$2$};
\end{scope}
\begin{scope}[every node/.style={font=\scriptsize,fill=white,inner sep=1pt}]
\node[text=pipethree] at (1,2.5) {$3$}; \node[text=pipethree] at (2,2.5) {$3$};
\node[text=pipethree] at (0.5,2) {$3$}; \node[text=pipetwo] at (1.5,2) {$2$};
\node[text=pipetwo] at (1,1.5) {$2$}; \node[text=pipetwo] at (0.5,1) {$2$};
\end{scope}
\end{tikzpicture}
\caption{The pipe dream $P = \{t_{12}, t_{21}\}$ of size $3$, with the labels on all edges. The fake crossing is shaded.}
\label{fig:size-3}
\end{figure}
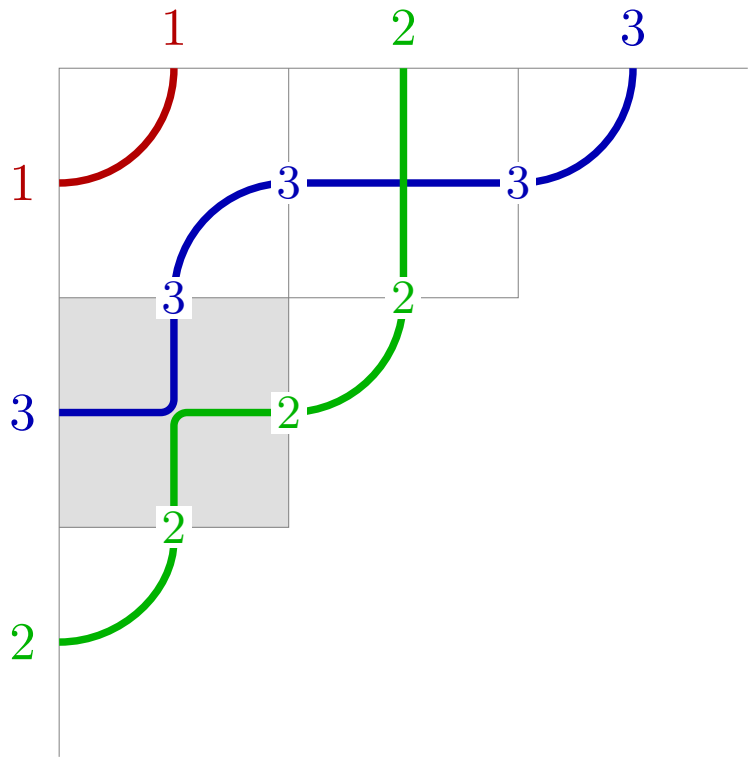

\begin{example}
\label{ex:size-3}
Figure~\ref{fig:size-3} shows the pipe dream $P = \{t_{12}, t_{21}\}$, with $n = 3$. The tile $t_{12}$ is a real crossing and the tile $t_{21}$ is a fake crossing, so $P^\red = \{t_{12}\}$. The labels along the left edge give $\partial(P) = 132$, which has one inversion.
\end{example}

\subsection*{Height functions}
We use coordinates $(i,j)$ on the grid, where $i$ increases downwards, $j$ increases rightwards, and $(0,0)$ is the northwest corner. Thus $t_{ij} = [i-1,i]\times[j-1,j]$, and the corners of $t_{ij}$ are
\[
\NW = (i-1,j-1),\qquad \NE = (i-1,j),\qquad \SW = (i,j-1),\qquad \SE = (i,j).
\]
A \emph{lattice point} is a point $(i,j)\in\ZZ^2$ with $i,j\geq 0$ and $i + j\leq n$.

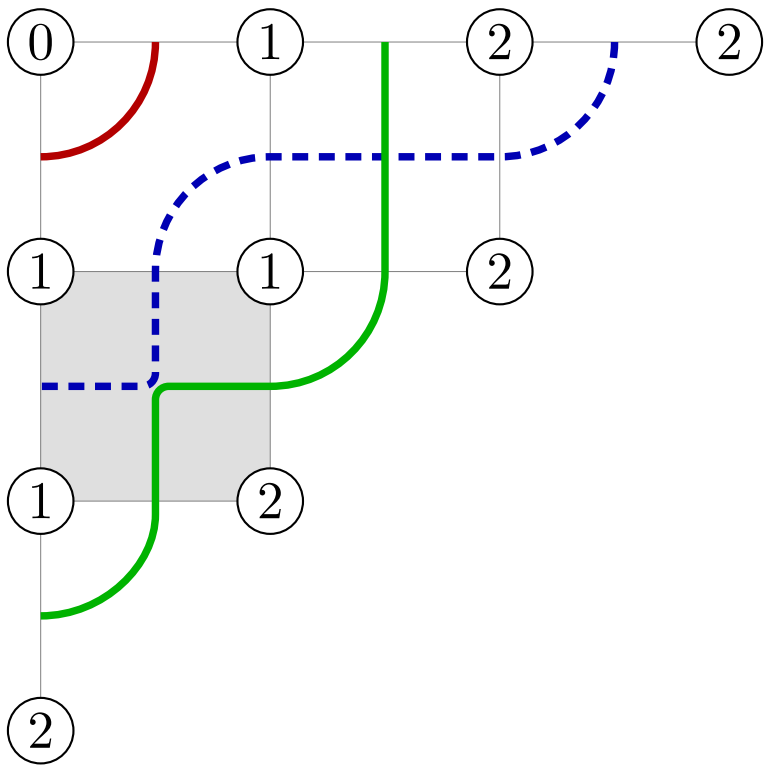
\begin{figure}[ht]
\centering
\begin{tikzpicture}[x=3.6em,y=3.6em,thick]
\fill[gray!25] (0,1) rectangle (1,2);
\draw[gray,ultra thin] (0,0) -- (0,3) -- (3,3);
\draw[gray,ultra thin] (0,1) -- (1,1) -- (1,3);
\draw[gray,ultra thin] (0,2) -- (2,2) -- (2,3);
\begin{scope}[line width=1.4pt]
\draw[pipeone] (0.5,3) to[out=-90,in=0] (0,2.5);
\draw[pipethree,densely dashed] (2.5,3) to[out=-90,in=0] (2,2.5) -- (1,2.5) to[out=180,in=90] (0.5,2) {[rounded corners=2.5pt] -- (0.5,1.5) -- (0,1.5)};
\draw[pipetwo] (1.5,3) -- (1.5,2) to[out=-90,in=0] (1,1.5) {[rounded corners=2.5pt] -- (0.5,1.5) -- (0.5,1)} to[out=-90,in=0] (0,0.5);
\end{scope}
\begin{scope}[every node/.style={circle,draw=black,line width=0.4pt,fill=white,font=\footnotesize,inner sep=1.5pt}]
\node at (0,3) {$0$}; \node at (1,3) {$1$}; \node at (2,3) {$2$}; \node at (3,3) {$2$};
\node at (0,2) {$1$}; \node at (1,2) {$1$}; \node at (2,2) {$2$};
\node at (0,1) {$1$}; \node at (1,1) {$2$};
\node at (0,0) {$2$};
\end{scope}
\end{tikzpicture}
\caption{The height function $H_2^P$, for $P = \{t_{12},t_{21}\}$. Pipes $1$ and $2$, which $H_2^P$ counts, are solid. Pipe $3$ is dashed.}
\label{fig:height}
\end{figure}

\begin{defn}
Let $P\subseteq T_n$ be a pipe dream and let $0\leq c\leq n$. The \demph{height function} $H_c^P$ is the function on lattice points so that $H_c^P(i,j)$ is the number of edges with label at most $c$ on a lattice path from $(0,0)$ to $(i,j)$ with unit steps to the right and down.
\end{defn}
The choice of lattice path does not matter, because the labels on the top and right edges of a tile are the same two labels as those on the left and bottom edges. See Figure~\ref{fig:height} for an example.

\begin{rem}
\label{rem:boundary}
On the boundary, we have
\[
H_c^P(0,j) = \min(j,c)\qquad\textup{ and }\qquad H_c^P(i,0) = \#\{i'\leq i\colon \partial(P)(i')\leq c\}.
\]
In particular, along the left edge, the numbers $H_c^P(i,0)$ are equal to the rank function $r_{\partial(P)}(i,c)$ of the permutation $\partial(P)$.
\end{rem}

\begin{rem}
The name \emph{height function} is inspired by integrable probability, cf.\ work of Morales--Panova--Petrov--Yeliussizov \cite[Section 2]{mppy25}. In the colored six-vertex model, one has a height function for each color $c$ which records the number of paths of color greater than $c$ that we step across when moving from one point to another. In our setting, $H_c^P(i,j)$ is the number of edges with label at most $c$ on a lattice path from $(0,0)$ to $(i,j)$, i.e., it's a complementary count.
\end{rem}

\begin{lem}
\label{lem:lipschitz}
Let $P\subseteq T_n$ be a pipe dream and let $0\leq c\leq n$. Then, any two lattice points $z$ and $z'$ satisfy
\[
|H_c^P(z) - H_c^P(z')|\leq |z - z'|_1,
\]
where $|\cdot|_1$ denotes $L^1$ distance.
\end{lem}
\begin{proof}
A unit step in any of the four cardinal directions changes $H_c^P$ by at most $1$ in absolute value. Any two lattice points $z,z'$ can be joined by a lattice path of length $|z-z'|_1$.
\end{proof}

Height functions satisfy the following local rule. For a tile with corners $\NW$, $\NE$, $\SW$, $\SE$, we have
\begin{equation}
\label{eqn:local-rule}
H_c^P(\SW) = \begin{cases} \max\left(H_c^P(\NW),\ H_c^P(\SE) - 1\right) &\textup{ at a cross tile,}\\ H_c^P(\NE) &\textup{ at a bump tile or a half-bump tile.}\end{cases}
\end{equation}
(See again Figure~\ref{fig:height}.)

The local rule does not involve $c$, and it does not distinguish between real and fake crossings. We will use the following consequence -- the ``first ingredient'' mentioned in the introduction -- several times.

\begin{lem}
\label{lem:comparison}
Fix a pipe dream $P\subseteq T_n$ and a rectangle $R = [i_0,i_1]\times[j_0,j_1]$ with integer endpoints. Let $f$ and $g$ be real-valued functions on the lattice points of $R$ with $i + j\leq n$ which both satisfy the local rule~\eqref{eqn:local-rule} at every tile of $P$ contained in $R$ (including half-bump tiles). Suppose that $|f - g|\leq \mu$ on the top side and the right side of $R$ for some $\mu \in\RR_{\geq 0}$. Then $|f - g|\leq \mu$ on all of $R$.
\end{lem}
\begin{proof}
A lattice point of $R$ with $i + j\leq n$ which is not on the top or right side of $R$ is the southwest corner of a tile contained in $R$. We claim that if $|f-g|\leq \mu$ at the three corners $\NW, \NE, \SE$ of a tile, then $|f-g|\leq \mu$ at the corner $\SW$: at a bump tile or a half-bump tile, this holds because $f(\SW) = f(\NE)$ and $g(\SW) = g(\NE)$, and at a cross tile, the inequalities $f\leq g + \mu$ at $\NW$ and $\SE$ imply
\[
f(\SW) = \max\left(f(\NW),\ f(\SE)-1\right)\leq\max\left(g(\NW)+\mu,\ g(\SE)+\mu-1\right) = g(\SW) + \mu.
\]
Exchanging the roles of $f$ and $g$, we also have $g(\SW)\leq f(\SW) + \mu$.
\end{proof}

\section{Lipschitz functions are nearly affine on most squares}
\label{sec:affine}

The main result of this section is the ``second ingredient'' mentioned in the introduction (Lemma~\ref{lem:affine}).

After rescaling, the height functions of a pipe dream of size $n$ become Lipschitz functions on the triangle
\[
T\colonequals \{(x,y)\in\RR^2\colon x,y\geq 0,\ x + y\leq 1\}.
\]
We say that $f = (f_0,\dots,f_m)$ is a \demph{Lipschitz tuple} if each $f_p\colon T\to\RR$ satisfies $|f_p(z) - f_p(z')|\leq |z - z'|_1$ for all $z,z'\in T$. A \demph{square} of side length $s > 0$ is a set of the form
\[
Q = [x,x+s]\times[y,y+s]\subseteq\RR^2\qquad\textup{ with } x,y\in\RR.
\]
The \demph{interior} of $Q$ is $(x,x+s)\times(y,y+s)$, and the \demph{area} of $Q$ is $s^2$.

\begin{defn}
Let $f$ be a Lipschitz tuple and let $\eta > 0$. A square $Q\subseteq T$ of side length $s$ is \demph{$\eta$-affine} for $f$ if there are affine functions $\lambda_0,\dots,\lambda_m$ on $\RR^2$ so that $|f_p - \lambda_p|\leq \eta s$ on $Q$ for all $p$.
\end{defn}

\begin{lem}
\label{lem:affine}
Let $m\geq 0$ and $\eta > 0$. There is a number $\delta_0\in(0,\eta]$ so that for every Lipschitz tuple $f = (f_0,\dots,f_m)$, there exists $\delta\in[\delta_0,\eta]$ with the following property:
\begin{equation}
\label{eqn:affine-property}
\tag{$\dagger$}
\begin{array}{c}
\textup{any collection of squares in $T$ with disjoint interiors and side lengths in $[\delta/2,\delta]$,}\\
\textup{none of which is $\eta$-affine for $f$, has total area at most $\eta$.}
\end{array}
\end{equation}
\end{lem}
A key point for us is that $\delta_0$ does not depend on $f$.
\begin{proof}
We first consider a single Lipschitz tuple $f$. By Rademacher's theorem, the functions $f_p$ are differentiable at almost every point $z\in T$. At such a point, $f_p$ is well approximated near $z$ by the affine function $z'\mapsto f_p(z) + \nabla f_p(z)\cdot(z'-z)$. To make this quantitative, for $\delta > 0$ let $A_\delta\subseteq T$ be the set of points $z$ at which every $f_p$ is differentiable and
\[
|f_p(z') - f_p(z) - \nabla f_p(z)\cdot(z'-z)|\leq \frac\eta4|z'-z|_1\qquad\textup{ for all $p$ and all $z'\in T$ with } |z'-z|_1\leq 2\delta.
\]
The set $A_\delta$ is measurable, since by continuity of $f_p$ it is enough to impose this inequality for $z'$ in a countable dense subset of $T$. As $\delta$ decreases to $0$, the sets $A_\delta$ increase, and the union contains every interior point of $T$ at which all $f_p$ are differentiable. Since this union contains almost every point of $T$, there is some $\delta\in(0,\eta]$ with $\area(T\setminus A_\delta)\leq \eta$.

If a square $Q\subseteq T$ of side length $s\leq\delta$ contains a point $z\in A_\delta$, then every $z'\in Q$ satisfies $|z'-z|_1\leq 2s$, so $Q$ is $\frac\eta2$-affine for $f$. Thus the squares of side length at most $\delta$ which are not $\frac\eta2$-affine for $f$ are contained in $T\setminus A_\delta$, and any collection of such squares with disjoint interiors has total area at most $\eta$. (This proves the lemma for a single Lipschitz tuple $f$, and in fact with $\frac\eta2$-affine in place of $\eta$-affine; it remains to show that $\delta$ can be bounded from below independently of $f$.)

Suppose now that the lemma is false. Then for every integer $\ell\geq 1/\eta$, there is a Lipschitz tuple $f^{(\ell)}$ so that~\eqref{eqn:affine-property} fails for $f^{(\ell)}$ and every $\delta\in[1/\ell,\eta]$. Adding constants to the functions $f^{(\ell)}_p$ does not affect~\eqref{eqn:affine-property}, so we may assume that $f_p^{(\ell)}(0,0) = 0$. By the Arzel\`a--Ascoli theorem, a subsequence of the $f^{(\ell)}$ converges uniformly to a Lipschitz tuple $f$. Let $\delta\in(0,\eta]$ be the number constructed in the first two paragraphs for this limit $f$, and pick $\ell$ in the subsequence so that $1/\ell\leq \delta$ and $|f_p^{(\ell)} - f_p|\leq\frac{\eta\delta}4$ on $T$ for all $p$. If a square of side length $s\in[\delta/2,\delta]$ is $\frac\eta2$-affine for $f$, then it is $\eta$-affine for $f^{(\ell)}$, because
\[
\frac{\eta s}2 + \frac{\eta\delta}4\leq \eta s.
\]
Consequently, squares of side length in $[\delta/2,\delta]$ which are not $\eta$-affine for $f^{(\ell)}$ are not $\frac\eta2$-affine for $f$, and~\eqref{eqn:affine-property} holds for $f^{(\ell)}$ and $\delta$. This is a contradiction.
\end{proof}

\section{Scaling up pipe dreams}
\label{sec:scaling}

This section consists of our proof of Theorem~\ref{thm:scaling}. We write
\[
h(\theta)\colonequals-\theta\log_2\theta - (1-\theta)\log_2(1-\theta)
\]
for the binary entropy function, and we will use the following standard bound.
\begin{lem}[{\cite[Chapter 10, Corollary 9]{ms77}}]
\label{lem:entropy}
Let $\ell\geq 1$ be an integer and let $\theta$ be a real number with $0 < \theta\leq\frac12$. Then
\[
\sum_{i=0}^{\lfloor \theta\ell\rfloor} \binom \ell i\leq 2^{h(\theta)\ell}.
\]
\end{lem}

Fix $\varepsilon > 0$. For an integer $m\geq 1$ and a real number $\eta > 0$, set
\[
\theta\colonequals 256m^2\eta + \frac2m.
\]
Choose $m$ large enough and then $\eta\leq\frac14$ small enough so that $\theta\leq\frac12$ and $3\eta + h(\theta)\leq\frac\varepsilon2$. Let $\delta_0$ be the number from Lemma~\ref{lem:affine}. The numbers $m,\eta,\theta,\delta_0$ depend only on $\varepsilon$, and they are fixed for the rest of this section. In what follows, the reader can just think of $m$ as large, and of $\eta$, $\theta$, and $\delta_0$ as small, and otherwise we will only use that $\eta$ is small relative to $\frac1{m^2}$.
\newtheorem*{thm:scaling}{Theorem~\ref{thm:scaling}}
\begin{thm:scaling}
For every $\varepsilon > 0$ there is an integer $n_0$ so that
\[
a(kn)\geq 2^{-\varepsilon k^2n^2}\cdot a(n)^{k^2}\qquad\textup{ for all } n\geq n_0 \textup{ and all } k \geq 1.
\]
\end{thm:scaling}

Let us write ``for $n$ large'' to mean that $n$ is larger than a constant which depends only on $m$, $\eta$, $\theta$, and $\delta_0$ (which in turn depend only on $\varepsilon$), and in particular not on $k$.
\begin{proof}[Proof of Theorem~\ref{thm:scaling}] \textbf{Step 1: Pipe dreams with similar height functions.}
The goal of this step is to replace the set of all reduced pipe dreams of size $n$ by a subset $\mathcal P$ which is almost as large, but whose members are similar enough that pieces of different members can be combined. More specifically, the staircase $T_n$ will be mostly covered by square blocks on which all pipe dreams in $\mathcal P$ have the same number of cross tiles and have height functions close to the same affine functions.

Let $\rho\colonequals\lfloor\eta\delta_0n/8\rfloor$, which is positive for $n$ large, and let
\[
c_p\colonequals\left\lfloor\frac{pn}m\right\rfloor\qquad\textup{ for } 0 \leq p\leq m.
\]
Sort the reduced pipe dreams $P\subseteq T_n$ into classes according to the values
\[
H_{c_p}^P(i,j)\qquad\textup{ for } 0\leq p\leq m \textup{ and lattice points } (i,j) \textup{ with } i + j\leq n \textup{ and } i,j\in \rho\ZZ.
\]
For $n$ large, there are at most
\[
\left(\frac n\rho+1\right)^2\leq\left(\frac{16}{\eta\delta_0}+1\right)^2
\]
such lattice points. For each lattice point and each of the $m+1$ values of $p$, there are at most $n+1$ possibilities for the value $H_{c_p}^P(i,j)$. The number of classes is therefore at most
\[
(n+1)^{(m+1)\left(\frac{16}{\eta\delta_0}+1\right)^2},
\]
which is a polynomial in $n$.

Let $\mathcal P_1$ be a class with the largest number of pipe dreams. Any two pipe dreams $P, P' \in \mathcal P_1$ are such that their $c_p$-th height functions agree on $(\rho\ZZ)^2$.

Rounding down the coordinates of a lattice point $(i,j)\in\ZZ^2$ to multiples of $\rho$ will move it by at most $2\rho$ in the $L^1$-norm $|\cdot|_1$. Hence, Lemma~\ref{lem:lipschitz} implies that any two $P,P'\in\mathcal P_1$ satisfy
\begin{equation}
\label{eqn:same-class}
|H_{c_p}^P - H_{c_p}^{P'}|\leq 4\rho\leq\frac{\eta\delta_0n}2\qquad\textup{ at all lattice points and for all } p.
\end{equation}

Pick any $P_0\in\mathcal P_1$. By Lemma~\ref{lem:lipschitz}, the functions $z\mapsto\frac1n H_{c_p}^{P_0}(nz)$, which are defined on $T\cap\frac1n\ZZ^2$, extend to a Lipschitz tuple $\overline H = (\overline H_0, \dots, \overline H_m)$ on $T$, e.g., defined by
\[
\overline H_p(z)\colonequals \min_v\left(\frac1nH_{c_p}^{P_0}(nv) + |z-v|_1\right),
\]
where $v$ ranges over $T\cap\frac1n\ZZ^2$.
Let $\delta\in[\delta_0,\eta]$ be as in Lemma~\ref{lem:affine} for the tuple $\overline H$, and set $K\colonequals\lfloor\delta n\rfloor$. For $n$ large we have $\frac Kn\in[\frac\delta2,\delta]$, and in particular $K\geq\frac{\delta_0n}2$.

We cut the staircase into \demph{blocks}
\[
B_{uv}\colonequals[uK,(u+1)K]\times[vK,(v+1)K]\qquad\textup{ for integers } u,v\geq 0 \textup{ with } (u+v+2)K\leq n.
\]

The last condition says that $B_{uv}$ is contained in $\{i + j\leq n\}$. See Figure~\ref{fig:blocks}, left.

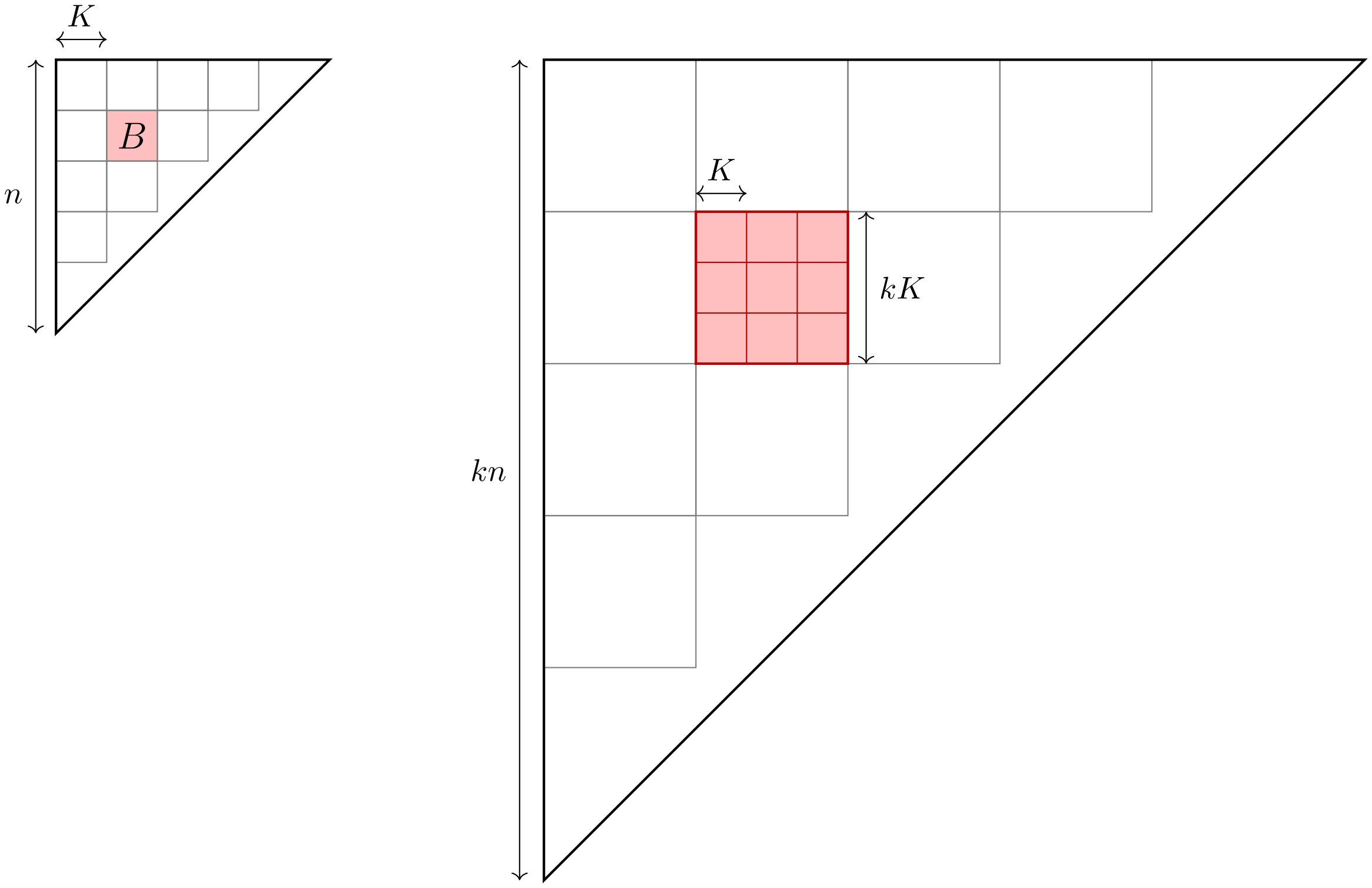
\begin{figure}[ht]
\centering
\begin{tikzpicture}[x=1em,y=1em]
\begin{scope}[x=0.27em,y=0.27em]
\fill[red!25] (5,-5) rectangle (10,-10);
\foreach \u/\v in {0/0,1/0,2/0,3/0,0/1,1/1,2/1,0/2,1/2,0/3}
  \draw[gray] (5*\u,-5*\v) rectangle (5*\u+5,-5*\v-5);
\draw[thick] (0,0) -- (27,0) -- (0,-27) -- cycle;
\node at (7.5,-7.5) {$B$};
\draw[<->] (0,2) -- (5,2) node[midway,above] {\footnotesize $K$};
\draw[<->] (-2,0) -- (-2,-27) node[midway,left] {\footnotesize $n$};
\end{scope}
\begin{scope}[xshift=13em,x=0.81em,y=0.81em]
\fill[red!25] (5,-5) rectangle (10,-10);
\foreach \u/\v in {0/0,1/0,2/0,3/0,0/1,1/1,2/1,0/2,1/2,0/3}
  \draw[gray] (5*\u,-5*\v) rectangle (5*\u+5,-5*\v-5);
\foreach \a in {1,2} {
  \draw[red!70!black] (5+5*\a/3,-5) -- (5+5*\a/3,-10);
  \draw[red!70!black] (5,-5-5*\a/3) -- (10,-5-5*\a/3);}
\draw[red!70!black,thick] (5,-5) rectangle (10,-10);
\draw[thick] (0,0) -- (27,0) -- (0,-27) -- cycle;
\draw[<->] (5,-4.4) -- (6.667,-4.4) node[midway,above] {\footnotesize $K$};
\draw[<->] (10.6,-5) -- (10.6,-10) node[midway,right] {\footnotesize $kK$};
\draw[<->] (-0.8,0) -- (-0.8,-27) node[midway,left] {\footnotesize $kn$};
\end{scope}
\end{tikzpicture}
\caption{Left: the staircase $T_n$ cut into blocks, with a good block $B$. Right: the staircase $T_{kn}$ for $k = 3$. Each of the $k^2$ small squares in $kB$ is filled with an element of $\mathcal P_B$.}
\label{fig:blocks}
\end{figure}

We say that a block $B$ is \demph{good} if the square $\frac1nB\subseteq T$ is $\eta$-affine for the Lipschitz tuple $\overline H$. Thus, for a good block $B$ there are affine functions $\lambda_{B,0},\dots,\lambda_{B,m}$ so that $|H_{c_p}^{P_0} - \lambda_{B,p}|\leq\eta K$ on the lattice points of $B$. Since $\frac{\eta\delta_0n}2\leq\eta K$, Equation~\eqref{eqn:same-class} gives
\begin{equation}
\label{eqn:affine-on-good}
|H_{c_p}^P - \lambda_{B,p}|\leq 2\eta K\qquad\textup{ on the lattice points of } B, \textup{ for all } P\in\mathcal P_1 \textup{ and all } p.
\end{equation}
We claim that there are at most $3\eta n^2$ tiles of $T_n$ which are not in any good block (i.e., that only a small proportion, at most roughly $6\eta$, of the tiles of $T_n$ is not in any good block): 
\begin{itemize}
\item the blocks which are not good have total area at most $\eta n^2$ by the choice of $\delta$, and
\item a tile $t_{ij}\in T_n$ which is not in any block lies in $[uK,(u+1)K]\times[vK,(v+1)K]$ for some $u,v\geq 0$ with $(u+v+2)K > n$, of which there are at most $2Kn\leq 2\eta n^2$ such tiles.
\end{itemize}

Sort the pipe dreams $P\in\mathcal P_1$ into classes according to the number of cross tiles of $P$ in each good block. There are at most $(\frac nK)^2\leq\frac4{\delta_0^2}$ blocks, so the number of classes is again bounded by $(n^2+1)^{4/\delta_0^2}$. Finally, take $\mathcal P$ to be a class with the maximal number of elements.

We record that $\mathcal P$ is almost as large as the set of all reduced pipe dreams of size $n$, namely,
\begin{equation}
\label{eqn:P-large}
|\mathcal P|\geq\frac{|\mathcal P_1|}{(n^2+1)^{4/\delta_0^2}} \geq \frac{a(n)}{(n+1)^{(m+1)(\frac{16}{\eta\delta_0}+1)^2}} \cdot \frac1{(n^2+1)^{4/\delta_0^2}}.\tag{$\sharp$}
\end{equation}
In particular, $|\mathcal P|\geq \frac{a(n)}{q(n)}$ for $q(n)$ a \emph{polynomial} in $n$.

For a good block $B$, write
\[
\mathcal P_B\colonequals\{P\cap B\colon P\in\mathcal P\}
\]
for the set of possible configurations of cross tiles in $B$. A pipe dream $P\in\mathcal P$ is determined by the configurations $P\cap B$ in the good blocks and by the tiles outside of the good blocks, so
\begin{equation}
\label{eqn:P-product}
|\mathcal P|\leq 2^{3\eta n^2}\prod_{B\textup{ good}}|\mathcal P_B|.\tag{$\flat$}
\end{equation}
\textbf{Step 2: Scaling up.} The goal of this step is to construct many pipe dreams of size $N \colonequals kn$ out of the pipe dreams in $\mathcal P$. They need not be reduced: later we show that they are \emph{almost} reduced and can be fixed at a tolerable cost.

For a pipe dream $P\subseteq T_n$, let $kP\subseteq T_N$ denote the pipe dream obtained by replacing each cross tile of $P$ by a $k\times k$ square of cross tiles, each bump tile by a $k\times k$ square of bump tiles, and each half-bump tile by a staircase of bump tiles with half-bump tiles on the antidiagonal. If $P$ is reduced, so is $kP$ (since the pipes of $kP$ move together in groups of $k$). Furthermore,
\begin{equation}
\label{eqn:scaled-rank}
H_{kc}^{kP}(kz) = k\cdot H_c^P(z)\qquad\textup{ for all lattice points $z$ and all } 0 \leq c\leq n.
\end{equation}
Fix a (necessarily reduced) pipe dream $P_*\in\mathcal P$. For a good block $B$, the scaled block $kB$ is a square of side length $kK$, which we cut into $k^2$ squares of side length $K$. A \demph{filling} $\tau$ is a choice of an element of $\mathcal P_B$ for each of the $k^2$ squares in $kB$, for each good block $B$. The choices are independent, so the number of fillings is $\prod_B|\mathcal P_B|^{k^2}$. Given a filling $\tau$, let $P_\tau\subseteq T_N$ be the pipe dream
\begin{itemize}
\item which agrees with $kP_*$ outside of the scaled good blocks, and
\item whose restriction to each of the $k^2$ squares in $kB$, for $B$ good, is a translate of the chosen element of $\mathcal P_B$.
\end{itemize}

See Figure~\ref{fig:blocks}, right. The pipe dream $P_\tau$ determines $\tau$. For a fixed good block $B$, all elements of $\mathcal P_B$ have the same number of cross tiles, namely $|P_*\cap B|$. So $P_\tau$ and $kP_*$ have the same number of cross tiles in each scaled good block, and they agree elsewhere. Lemma~\ref{lem:real-crossings} gives
\[
|P_\tau| = k^2|P_*| = k^2 \cdot \inv(\partial(P_*)).
\]
(We remark, by the way, that $\partial(kP_*)$ is the permutation $\partial(P_*) \otimes 1^k$, cf.\ \cite[Conjecture 4.1]{mpp19}.)

The pipe dream $P_\tau$ need not be reduced. Our next goal will be to show that $P_\tau$ has at most $\theta N^2$ fake crossings.

\noindent\textbf{Step 3: Comparing height functions.} The goal of this step is to show that the height functions of $P_\tau$ are close to those of $kP_*$. More specifically, we claim that for $n$ large, all $p$, and all lattice points $z = (i,j)$ with $i + j\leq N$,
\begin{equation}
\label{eqn:rank-close}
\left|H_{kc_p}^{P_\tau}(z) - H_{kc_p}^{kP_*}(z)\right|\leq 32\eta N.\tag{$\star$}
\end{equation}

Fix $p$, and write $f\colonequals H_{kc_p}^{P_\tau}$ and $g\colonequals H_{kc_p}^{kP_*}$. For integers $u,v\geq 0$, consider the scaled block
\[
R_{uv}\colonequals[ukK,(u+1)kK]\times[vkK,(v+1)kK]
\]
and let $M_{uv}$ denote the maximum of $|f-g|$ over the lattice points in $R_{uv}$ with $i + j\leq N$. We set $M_{uv} = 0$ if there are no such lattice points. We also set $M_{-1,v}\colonequals 0$.

The right side of $R_{uv}$ is contained in $R_{u,v+1}$, while the top side of $R_{uv}$ is contained in $R_{u-1,v}$ if $u\geq 1$, and in the line $\{i = 0\}$ if $u = 0$. By Remark~\ref{rem:boundary}, $f = g$ on the line $\{i = 0\}$. Thus $|f-g|\leq\max(M_{u-1,v},M_{u,v+1})$ on the top side and the right side of $R_{uv}$.

If $R_{uv}$ is not a scaled good block, then $P_\tau$ and $kP_*$ agree on $R_{uv}$, and Lemma~\ref{lem:comparison} gives
\begin{equation}
\label{eqn:bad-step}
M_{uv}\leq\max(M_{u-1,v},M_{u,v+1}).
\end{equation}
If $R_{uv}$ is a scaled good block, we claim that
\begin{equation}
\label{eqn:good-step}
M_{uv}\leq\max(M_{u-1,v},M_{u,v+1}) + 16\eta kK.
\end{equation}

To prove~\eqref{eqn:good-step}, write $R_{uv} = kB$, let $\lambda\colonequals\lambda_{B,p}$ be the affine function as in Equation~\eqref{eqn:affine-on-good}, and define the affine function $\Lambda(z)\colonequals k\lambda(z/k)$. We will compare both $f$ and $g$ to $\Lambda$.

First we compare $g$ to $\Lambda$. By~\eqref{eqn:affine-on-good} and~\eqref{eqn:scaled-rank}, we have $|g-\Lambda|\leq 2\eta kK$ at the points of $kB$ whose coordinates are multiples of $k$. By~\eqref{eqn:affine-on-good} and the fact that a unit step east or south changes $H_{c_p}^{P_*}$ by $0$ or $1$, the partial derivatives of $\lambda$ have absolute value at most $1 + 4\eta\leq 2$. The same is true of $\Lambda$, because $\Lambda$ and $\lambda$ have the same gradient. Rounding down the coordinates of a lattice point of $kB$ to multiples of $k$ moves this point by at most $2k$ in the norm $|\cdot|_1$, which changes $g$ by at most $2k$ and $\Lambda$ by at most $4k$. Hence
\begin{equation}
\label{eqn:g-Lambda}
|g - \Lambda|\leq 2\eta kK + 6k\leq 4\eta kK\qquad\textup{ on the lattice points of } kB,
\end{equation}
where the second inequality holds for $n$ large, because $K\geq\frac{\delta_0n}2\geq\frac3\eta$ for $n$ large.

Next we compare $f$ to $\Lambda$. Let $S$ be one of the $k^2$ squares of side length $K$ in $kB$. The restriction of $P_\tau$ to $S$ is a translate of $P\cap B$ for some $P\in\mathcal P$. Let $d\in\ZZ^2$ be the vector with $S = B + d$. Since $\Lambda$ and $\lambda$ have the same gradient, there is a constant $C\in\RR$ so that $\Lambda(z) = \lambda(z-d) + C$. Consider the function
\[
f_S(z)\colonequals H_{c_p}^P(z-d) + C\qquad\textup{ on the lattice points of } S.
\]
This function satisfies the local rule for the tiles of $P_\tau$ in $S$, because $H_{c_p}^P$ satisfies the local rule for the tiles of $P$ in $B$. Moreover, $|f_S - \Lambda|\leq 2\eta K$ on $S$ by~\eqref{eqn:affine-on-good}. If $|f-\Lambda|\leq \mu$ on the top side and right side of $S$, then $|f - f_S|\leq \mu + 2\eta K$ on these two sides, so Lemma~\ref{lem:comparison} implies that $|f-f_S|\leq \mu + 2\eta K$ on $S$, and hence
\begin{equation}
\label{eqn:small-square}
|f-\Lambda|\leq \mu + 4\eta K\qquad\textup{ on } S.
\end{equation}
We now apply~\eqref{eqn:small-square} repeatedly. By~\eqref{eqn:g-Lambda}, we have $|f-\Lambda|\leq\max(M_{u-1,v},M_{u,v+1}) + 4\eta kK$ on the top side and right side of $kB$. Starting from any of the $k^2$ squares, and moving in each step to the square above or to the square to the right, we leave $kB$ after passing through at most $2k-1$ squares. We conclude that
\begin{align*}
|f-\Lambda|&\leq\max(M_{u-1,v},M_{u,v+1}) + 4\eta kK + (2k-1)\cdot 4\eta K\\&\leq\max(M_{u-1,v},M_{u,v+1}) + 12\eta kK, \qquad\qquad\qquad\qquad\textup{ on } kB.
\end{align*}
Together with~\eqref{eqn:g-Lambda}, this proves~\eqref{eqn:good-step}.

Finally, fix $u,v\geq 0$ and apply~\eqref{eqn:bad-step} and~\eqref{eqn:good-step} repeatedly, starting from $R_{uv}$. Each step goes from a square $R_{u'v'}$ to the square $R_{u'-1,v'}$ above it or the square $R_{u',v'+1}$ to the right of it. We stop when we reach the top edge of the grid or a square without lattice points in $\{i + j\leq N\}$. This bounds $M_{uv}$ by $16\eta kK$ times the number of scaled good blocks that we visit. Each step increases $v'-u'$ by $1$. A good block $B_{u'v'}$ satisfies $u' + v'\leq\frac nK - 2$, and hence $|u'-v'|\leq\frac nK - 2$. Therefore we visit at most $\frac{2n}K$ scaled good blocks, and
\[
M_{uv}\leq 16\eta kK\cdot\frac{2n}K = 32\eta N.
\]
\textbf{Step 4: Counting fake crossings.} Here we establish the ``third ingredient'' mentioned in the introduction. Let $w\colonequals\partial(P_*)\in S_n$ and $W\colonequals\partial(P_\tau)\in S_N$. We shall show that, for $n$ large, the closeness~\eqref{eqn:rank-close} of height functions implies closeness
\begin{equation}
\label{eqn:inv-close}
|\inv(W) - k^2\inv(w)|\leq\theta N^2 \tag{$\star\star$}
\end{equation}
of the number of real crossings.

For $1\leq p\leq m$, let $I_p\colonequals\{c_{p-1}+1,\dots,c_p\}$ and $kI_p\colonequals\{kc_{p-1}+1,\dots,kc_p\}$. The sets $I_p$ partition $[n]$ and the sets $kI_p$ partition $[N]$. For $n\geq m$ we have $|I_p|\leq\frac nm + 1\leq\frac{2n}m$. Set
\[
A_{pq}\colonequals\#\{i\in kI_p\colon W(i)\in kI_q\}\qquad\textup{ and }\qquad A'_{pq}\colonequals k\cdot\#\{i\in I_p\colon w(i)\in I_q\}.
\]
(The numbers $A_{pq}$ and $A'_{pq}/k$ count dots in the Rothe diagrams of $W$ and of $w$; see Figure~\ref{fig:dots}.)

\begin{figure}[ht]
\begin{center}
\begin{tikzpicture}[scale=0.22]
\begin{scope}[shift={(0,0)}]
\fill[pipeone!18] (9,-9) rectangle (18,-18);
\draw[gray!35,very thin,step=3] (0,-27) grid (27,0);
\draw[thick] (0,-27) rectangle (27,0);
\foreach\x in {9,18} {\draw (\x,0) -- (\x,-27); \draw (0,-\x) -- (27,-\x);}
\foreach\x/\y in {19.5/1.5,4.5/4.5,1.5/7.5,25.5/10.5,22.5/19.5,13.5/22.5,7.5/25.5} \fill (\x,-\y) circle (0.8);
\foreach\x/\y in {16.5/13.5,10.5/16.5} \fill[pipeone] (\x,-\y) circle (0.8);
\foreach\p in {1,2,3} {\node[left] at (0,4.5-9*\p) {$I_\p$}; \node[above] at (9*\p-4.5,0) {$I_\p$};}
\node[below] at (13.5,-27.4) {$w$};
\end{scope}
\begin{scope}[shift={(36,0)}]
\fill[pipeone!18] (9,-9) rectangle (18,-18);
\draw[gray!35,very thin,step=1] (0,-27) grid (27,0);
\draw[thick] (0,-27) rectangle (27,0);
\foreach\x in {9,18} {\draw (\x,0) -- (\x,-27); \draw (0,-\x) -- (27,-\x);}
\foreach\x/\y in {1.5/0.5,18.5/1.5,0.5/2.5,19.5/3.5,3.5/4.5,20.5/5.5,2.5/6.5,6.5/7.5,8.5/8.5,24.5/9.5,26.5/12.5,25.5/14.5,5.5/17.5,22.5/18.5,11.5/19.5,4.5/20.5,23.5/21.5,21.5/22.5,14.5/23.5,7.5/24.5,13.5/25.5,12.5/26.5} \fill (\x,-\y) circle (0.36);
\foreach\x/\y in {9.5/10.5,17.5/11.5,15.5/13.5,10.5/15.5,16.5/16.5} \fill[pipeone] (\x,-\y) circle (0.36);
\foreach\p in {1,2,3} {\node[left] at (0,4.5-9*\p) {$3I_\p$}; \node[above] at (9*\p-4.5,0) {$3I_\p$};}
\node[below] at (13.5,-27.4) {$W$};
\end{scope}
\end{tikzpicture}
\end{center}
\caption{The dots of $w\in S_9$ (left) and of $W\in S_{27}$ (right), for $m = 3$ and $k = 3$. The shaded box on the left contains two dots of $w$, so $A'_{22} = 3\cdot 2 = 6$. The shaded box on the right contains five dots of $W$, so $A_{22} = 5$.}
\label{fig:dots}
\end{figure}
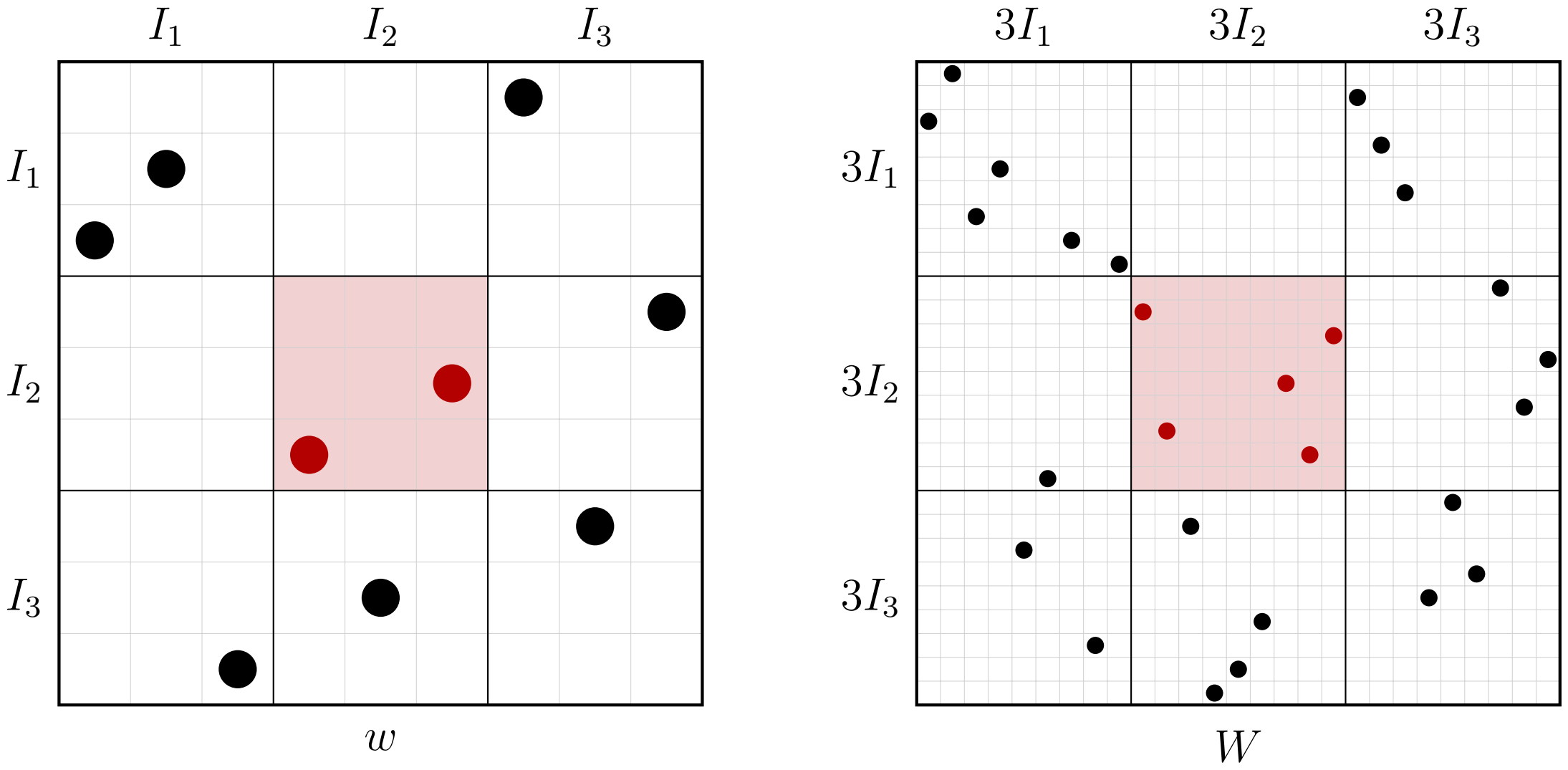

By Remark~\ref{rem:boundary}, the height functions $H_{kc}^{P_\tau}(kc',0)$ count dots of $W$ in the first $kc'$ rows and first $kc$ columns. Hence
\[
A_{pq}=H_{kc_q}^{P_\tau}(kc_p,0)-H_{kc_q}^{P_\tau}(kc_{p-1},0)-H_{kc_{q-1}}^{P_\tau}(kc_p,0)+H_{kc_{q-1}}^{P_\tau}(kc_{p-1},0).
\]
Similarly, because $H_{kc}^{kP_*}(kz) = k \cdot H_c^{P_*}(z)$, we have
\[
A'_{pq}=H_{kc_q}^{kP_*}(kc_p,0)-H_{kc_q}^{kP_*}(kc_{p-1},0)-H_{kc_{q-1}}^{kP_*}(kc_p,0)+H_{kc_{q-1}}^{kP_*}(kc_{p-1},0).
\]
Hence, because the height functions $H^{kP_*}$ and $H^{P_\tau}$ differ by at most $32\eta N$ (cf.\ \eqref{eqn:rank-close}), we get
\[
|A_{pq} - A'_{pq}|\leq 4\cdot 32\eta N = 128\eta N.
\]

Most inversions of $W$ and $w$ are ``witnessed'' by the partitions of $[N]$ and $[n]$ into $kI_p$ and $I_p$ respectively, and hence the lengths of the permutations $W$ and $w$ can be computed to high accuracy out of the numbers $A_{pq}$ and $A'_{pq}$. More precisely, If $i < i'$ is an inversion of $W$ with
\[
i\in kI_p, \quad W(i)\in kI_, \quad i'\in kI_{p'}, \quad W(i')\in kI_{q'},
\]
then $p\leq p'$ and $q\geq q'$. Conversely, if $p < p'$ and $q > q'$, then every such pair is an inversion. Thus
\[
\inv(W) = \sum_{\substack{p < p'\\q > q'}}A_{pq}A_{p'q'} + e,
\]
where $e\geq 0$ is the number of inversions with $p = p'$ or $q = q'$. The number of pairs with $p = p'$ is at most $\frac12\sum_p|kI_p|^2\leq\frac12\cdot\frac{2N}m\cdot N = \frac{N^2}m$, and symmetrically the number of pairs with $q = q'$ is also at most $\frac{N^2}m$. So $0\leq e\leq\frac{2N^2}m$. By the same argument for $w$,
\[
k^2\inv(w) = \sum_{\substack{p < p'\\q > q'}}A'_{pq}A'_{p'q'} + e',\qquad\textup{ where } 0\leq e'\leq\frac{2N^2}m.
\]
Finally,
\[
\sum_{p,q}A_{pq} = \sum_{p,q}A'_{pq} = N,
\]
so
\begin{align*}
\sum_{\substack{p < p'\\q > q'}}|A_{pq}A_{p'q'} - A'_{pq}A'_{p'q'}|
&\leq\sum_{p,q,p',q'}\Big(\underbrace{|A_{pq} - A'_{pq}|}_{\leq 128\eta N}\cdot A_{p'q'} + A'_{pq}\cdot\underbrace{|A_{p'q'} - A'_{p'q'}|}_{\leq 128\eta N}\Big)\\
&\leq 2\cdot m^2\cdot 128\eta N\cdot N = 256m^2\eta N^2.
\end{align*}
Combining, we obtain
\[
|\inv(W) - k^2\inv(w)|\leq\left(256m^2\eta + \frac2m\right)N^2 = \theta N^2,
\]
as claimed in~\eqref{eqn:inv-close}.

Because the pipe dream $P_\tau$ has $\inv(W)$ real crossings and $k^2\inv(w)$ many crossings in total, Equation~\eqref{eqn:inv-close} implies that the number of fake crossings is at most
\[
|P_\tau\setminus P_\tau^\red| = k^2\inv(w) - \inv(W)\leq\theta N^2.
\]
\textbf{Step 5: Conclusion.} For every filling $\tau$, the pipe dream $P_\tau^\red\subseteq T_N$ is reduced by Lemma~\ref{lem:real-crossings}. We can recover $P_\tau$, and hence $\tau$, from $P_\tau^\red$ together with the set $P_\tau\setminus P_\tau^\red$ of fake crossings. Since $|P_\tau \setminus P_\tau^\red| \leq \theta N^2$, Lemma~\ref{lem:entropy}, applied with $\ell = N^2$, says that there are at most $2^{h(\theta)N^2}$ possibilities for the set $P_\tau \setminus P_\tau^\red$. So at most $2^{h(\theta)N^2}$ fillings $\tau$ give rise to the same reduced pipe dream $P_\tau^\red$, and
\[
a(N)\geq 2^{-h(\theta)N^2}\prod_{B\textup{ good}}|\mathcal P_B|^{k^2}\overset{\eqref{eqn:P-product}}\geq 2^{-h(\theta)N^2}\left(2^{-3\eta n^2}|\mathcal P|\right)^{k^2} \overset{\eqref{eqn:P-large}}\geq 2^{-(h(\theta) + 3\eta)k^2n^2}\left(\frac{a(n)}{q(n)}\right)^{k^2},
\]
where $q$ is a polynomial in $n$.

By our choice of $m$ and $\eta$, we have $h(\theta) + 3\eta\leq\frac\varepsilon2$. Since $q$ is a polynomial, we have $q(n)\leq 2^{\varepsilon n^2/2}$ for $n$ large. Thus
\[
a(kn)\geq 2^{-\varepsilon k^2n^2}\cdot a(n)^{k^2}
\]
for all $k\geq 1$ and all $n$ larger than a constant depending only on $\varepsilon$. This proves Theorem~\ref{thm:scaling}.
\end{proof}

\section{Existence of the limit}
\label{sec:main}

\newtheorem*{thm:main}{Theorem~\ref{thm:main}}
\begin{thm:main}
The limits $\lim_{n\to\infty}\frac1{n^2}\log_2u(n)$ and $\lim_{n\to\infty}\frac1{n^2}\log_2a(n)$ exist, and they are equal.
\end{thm:main}
\begin{proof}
Set $\alpha(n)\colonequals\frac1{n^2}\log_2a(n)$, so that $0\leq\alpha(n)\leq\frac12$. Let $\varepsilon > 0$ and let $n_0$ be as in Theorem~\ref{thm:scaling}. Fix $n\geq n_0$. For $N\geq n$, set $k\colonequals\lfloor N/n\rfloor$. Since $a(N)\geq a(kn)$, Theorem~\ref{thm:scaling} gives
\[
\alpha(N)\geq\left(\frac{kn}N\right)^2\alpha(kn)\geq\left(\frac{kn}N\right)^2(\alpha(n)-\varepsilon).
\]
As $N\to\infty$ with $n$ fixed, we have $\frac{kn}N\to 1$, and hence $\liminf_{N\to\infty}\alpha(N)\geq\alpha(n)-\varepsilon$. This holds for all $n\geq n_0$, so
\[
\liminf_{N\to\infty}\alpha(N)\geq\limsup_{n\to\infty}\alpha(n)-\varepsilon.
\]
Since $\varepsilon > 0$ was arbitrary, $\lim_{n\to\infty}\alpha(n)$ exists.

For $u(n)$, the inequalities $u(n)\leq a(n)\leq n!\cdot u(n)$ give
\[
0\leq\alpha(n)-\frac{\log_2u(n)}{n^2}\leq\frac{\log_2(n!)}{n^2}\leq\frac{\log_2n}n,
\]
and the right-hand side tends to $0$. Thus $\frac1{n^2}\log_2u(n)$ converges to the same limit.
\end{proof}

\end{document}